\documentclass[12pt,oneside,reqno]{amsart}
\newtheorem{theorem}{Theorem}[section]
\newtheorem{lemma}[theorem]{Lemma}

\theoremstyle{definition}
\newtheorem{definition}[theorem]{Definition}
\newtheorem{example}[theorem]{Example}

\newtheorem{proposition}[theorem]{Proposition}
\theoremstyle{remark}

\numberwithin{equation}{section}

\usepackage{enumerate}
\usepackage{enumitem}
\usepackage{bm}
\usepackage{amssymb}
\numberwithin{equation}{section}  
\usepackage{hyperref}
\def \C{\mathbb{C}}

\def \N{\mathbb{N}}

\def \Q{\mathbb{Q}}

\def \Z{\mathbb{Z}}

\begin{document}

\title{Greatest common divisors for multi-recurrence sequences}
\author{Parvathi S Nair and S. S. Rout}%
\address[Parvathi S Nair]{Department of Mathematics, National Institute of Technology Calicut, 
Kozhikode-673 601, India.}
\email[]{parvathisnair60@gmail.com, parvathi\_p220245ma@nitc.ac.in}
\address[S. S. Rout]{Department of Mathematics, National Institute of Technology Calicut, 
Kozhikode-673 601, India.}
\email[]{sudhansu@nitc.ac.in}

\begin{abstract}
We establish results related to the greatest common divisor problem for non-degenerate multi-recurrence sequences. This work is motivated by the work of Grieve-Wang, Levin, and others.
\end{abstract}

\maketitle
\section{introduction}
In 2003, Bugeaud et al. \cite{Bugeaud2003} initiated a new line of research on the greatest common divisors. They used the powerful tool Schmidt's subspace theorem to prove the following result.
\begin{theorem}\label{thm0}
Let $a, b$ be multiplicatively independent
integers. Then for every $\epsilon > 0$,
\[\log \gcd (a^n-1, b^n-1)\leq \epsilon n\]
for all but finitely many positive integers $n$.    
\end{theorem}
Corvaja and Zannier \cite{corv2003} and independently, Hern{\'a}ndez and Luca \cite{Hernandez2003} improved this theorem by replacing $a^n$ and $b^n$ by multiplicatively independent $S$-unit integers $u$ and $v$. In \cite{Luca2005}, Luca generalized this result to $u$ and $v$, which are close to $S$-units. Luca studied the greatest common divisors of binary linear recurrences in the same paper. In 2005, Corvaja and Zannier \cite{corv2005} studied the problem in \cite{corv2003} by replacing $u$ and $v$ by elements of a finitely generated subgroup and by replacing $u-1$ and $v-1$ by other pairs of polynomials.

As in \cite{levin2019}, we define the {\em generalised logarithmic greatest  common divisor} of two algebraic numbers $\alpha$ and $\beta$, not both zero, to be 
\[\log \gcd (\alpha, \beta):=-\sum_{\nu \in M_K}\log^-\max\{|\alpha|_{\nu}, |\beta|_{\nu}\}\]
where $K$ is a number field containing both $\alpha$ and $\beta$ and for a positive real number $a$, $\log^-(a):=\min \{0, \log (a)\}$.
In \cite{levin2019} Levin proved the following result.
\begin{theorem}\label{thmlevin}
Let $\Gamma$ be a finitely generated subgroup of $\mathbb{G}_m^{r}(\overline{\Q})$. Suppose that $f, g \in \overline{\Q}[x_1,\ldots, x_r]$ are non-constant coprime polynomials which do not both vanish at the origin. For $\epsilon>0$, there exists a finite union $Z$ of translates of proper algebraic subgroups of $\mathbb{G}_m^{r}$ such that 
\[\log \gcd (f({\bf u}), g({\bf u}))<\epsilon \max_i\{h(u_i)\}\] for all ${\bf u}=(u_1,\ldots, u_r)\in \Gamma \backslash Z$.
\end{theorem}
As an application of Theorem \ref{thmlevin}, Levin classified the case when terms from two simple linear recurrence sequences can have a large greatest common divisor. In $2020$, Grieve and Wang \cite{Grieve2020} obtained a moving form, in the sense of \cite{Ru1997}, of Theorem \ref{thmlevin} and thereby derived consequences for the greatest common divisors of pairs of linear recurrence sequences defined over a number field. In \cite{Xiao2024}, Xiao generalized the work of Levin \cite{levin2019} and bounded the greatest common divisors of co-prime multi-variable polynomials evaluated at algebraic numbers. Also, in the same paper, Xiao improved the results of Grieve and Wang \cite{Grieve2020} by proving results on the greatest common divisors of terms from two linear recurrence sequences. The main purpose of our current article is to establish the result of Grieve and Wang for multi-recurrences.

By a linear recurrence sequence, we mean a sequence of complex numbers $(U(n))_n$, which are defined by
\begin{equation}\label{rec}
U(n)=\sum_{i=1}^r u_i(n)\alpha_{i}^n.  
\end{equation}
for non-zero polynomials $0\neq u_i(x)\in \C[x]$ and $\alpha_i\in \C^{\times}$. If we allow more than one parameter, we can generalize \eqref{rec} to
\begin{equation}\label{multi}
U({\bf n})=U(n_1,\ldots,n_t)=\sum_{i=1}^r u_i(n_1,\ldots,n_t)\alpha_{i1}^{n_1}\cdots\alpha_{it}^{n_t},  \end{equation}
where $t,r$ are positive integers, $u_1,\ldots, u_r$ are polynomials in the $t$ variables, and $n_1,\ldots,n_t$ are non-negative integers. The polynomial-exponential function $U: \Z^t\to K$, with ${\bf n}=(n_1, \ldots, n_t)\mapsto U({\bf n})$, is called a multi-recurrence sequence and \eqref{multi} is called its power sum representation. We use the notation ${\bm \alpha}_i=(\alpha_{i1},\ldots, \alpha_{it})$ to denote the $i$-th root of $U$ and ${\bm \alpha}_i^{\bf n}=\alpha_{i1}^{n_1}\ldots \alpha_{it}^{n_t}$ for $i=1, \ldots, r$. For notational convenience, \eqref{multi} can be written as 
\begin{equation}\label{polyexp}
U({\bf n})=\sum_{i=1}^r u_i({\bf n})\bm{\alpha}_{i}^{\bf n}.  \end{equation}
The recurrence $U({\bf n})$ satisfying \eqref{polyexp} is said to be {\em non-degenerate} if there exists no ${\bf n}\neq {\bf 0}$ such that $\bm{\alpha}_i^{\bf n}=\bm{\alpha}_j^{\bf n}$ for every $1\leq i<j\leq r$. It is algebraic if $u_i(x_1, \ldots, x_t)\in \overline{\Q}[x_1, \ldots, x_t]$ and $\alpha_{ij} \in \overline{\Q}^{\times}$. We say that the sequence $(U({\bf n}))$ is defined over a number field $K$ if the coefficients and bases $\alpha_{i1}, \ldots, \alpha_{it}$ are elements of $K$ for $i=1,\ldots, r$. 

In \cite{Fuchus}, Fuchs considered the following polynomial-exponential function
\[U({{\bf n}})^{(0)}y^{d}+U({{\bf n}})^{(1)}y^{d-1}+\cdots+U({{\bf n}})^{(d)}=0,\] where $U({{\bf n}})^{(i)}$ are multi-recurrences and ${\bf n}=(n_1,\dots, n_t)$. Under certain conditions, he proved that there exist only finitely many multi-recurrences $V({{\bf n}})^{(1)},\ldots, V({{\bf n}})^{(s)}$ such that for all solutions
\[(n_1,\dots, n_k, y)\in \N^k\times \Z,\] 
we have either $V({{\bf n}})^{(i)}=0$ or $y=V({{\bf n}})^{(j)}$ for certain $1\leq i,j \leq s$, respectively. In \cite{Growth}, Fuchs and Heintze obtained bound on the growth of multi-recurrences. They established a bound for the size of multi-recurrence depending on some index $i_0$ satisfying the condition that there exists no subset $I$ containing $i_0$ such that the sub-sum on $I$ vanishes. The bound obtained in their work was already known, having been stated by van der Poorten and Schlickewei \cite{van der} approximately forty years ago. In \cite{Noubissie}, Fuchs and Noubissie proved a quantitative version of this result by providing an explicit upper bound for the maximal possible growth rate of a multi-recurrence. In their paper, they also obtained a function field analogue of the result.

We need the following definition before stating our main result. Consider 
\begin{align}\label{eqmul}
\begin{split}
&U({\bf m})=\sum_{i=1}^r u_i({\bf m})\bm{\alpha}_{i}^{\bf m}, \quad \mbox{and}\;\;   
V({\bf n})=\sum_{i=1}^s v_i({\bf n})\bm{\beta}_{i}^{\bf n}.
\end{split}
\end{align}
For a tuple ${\bf n}=(n_1,\ldots, n_t)$, we let $\max({\bf n}):=\max\{|n_1|,\ldots, |n_t|\}$.
\begin{definition}
Let $(U({\bf m}))$ and $(V({\bf n}))$ be multi-recurrences defined over a number field $K$. We denote $\Gamma_U$ and $\Gamma_V$, respectively, for the multiplicative group generated by the bases for the roots of $U$ and $V$. We say that $U$ and $V$ are separated if $\Gamma_U \cap \Gamma_V=\{1\}$.
\end{definition}
We are now ready to state our main result, which studies the structure of pairs of non-degenerate multi-recurrence sequences having larger greatest common divisors.
\begin{theorem}\label{thm1}
Let $U({\bf m}), V({\bf n})$
be non-degenerate multi-recurrences as in \eqref{eqmul} defined over a number field $K$, such that the bases  $$\alpha_{i1},\ldots, \alpha_{it}, \beta_{j1},\ldots, \beta_{jt} \text{ with } 1\leq i\leq r, ~ 1\leq j\leq s$$ together generate a torsion-free multiplicative subgroup $\Gamma$ of $K^{\times}$. Assume that the set of tuples $(\bm{m}, \bm{n})$ satisfying $U({\bf m})V({\bf n})=0$ is finite.  Suppose that for all $v\in M_K$, there exist $i\in \{1, \ldots, r\}$ or $h\in \{1, \ldots, s\}$ with 
\begin{equation}\label{eqonmod}
|\alpha_{i, j}|_v\geq 1 \text{ or } |\beta_{h, j}|_v\geq 1 \text{ for all } 1\leq j\leq t. 
\end{equation} 
Let $\epsilon>0$ and consider the equation
\begin{equation}\label{eq1}
\log \gcd (U({\bf m}), V({\bf n}))>\epsilon \max \{\max({\bf m}), \max({\bf n})\}  
\end{equation}for $({\bf m}, {\bf n}) \in \N^t\times \N^t$. Then 
\begin{itemize}
\item for ${\bf m}={\bf n}$ if \eqref{eq1} is valid for all but finitely many $({\bf n}, {\bf n}) \in \N^t\times \N^t$, then $U$ and $V$ have a non-trivial common factor in the ring of multi-recurrences $R_{\Gamma}$.
\item  for ${\bf m}\neq {\bf n}$ if \eqref{eq1} is valid for all but finitely many $({\bf m}, {\bf n}) \in \N^t\times \N^t$ then the multi-recurrences $U$ and $V$ are not separated. Furthermore, for any infinite set of tuples $({\bf m}, {\bf n}) \in \N^t\times \N^t$ satisfying \eqref{eq1}, there exist finitely many sets of integers 
\[(a_1, \dots, a_t, b_1,\ldots, b_t)\in \Z^{2t}\] satisfying
\[|m_1a_1+n_1b_1+\cdots+m_ta_t+n_tb_t|=o(\max \{\max({\bf m}), \max({\bf n})\})\]
for $\max({\bf m})$ or $\max({\bf n})$ sufficiently large.
\end{itemize}
\end{theorem}
\begin{example}
The conclusions of Theorem \ref{thm1} can be illustrated using the following example. Consider the multi-recurrences \[U(m_1,m_2)=m_1(2^{m_1}3^{m_2}+1) \text{ and } V(n_1,n_2)=n_1^2(2^{n_1}3^{n_2}+1).\] 
Here, the bases for the roots of $U$ and $V$ generate the torsion-free group $\langle 2,3\rangle$. Also, there are no tuples ${\bm m}=(m_1,m_2)$ and ${\bm n}=(n_1,n_2)$ such that $U({\bm m})V({\bm n})=0$.
Comparing with \eqref{eqmul}, we get $u_1({\bm m})=u_2({\bm m})=m_1, v_1({\bm n})=v_2({\bm n})=n_1^2, \alpha_{11}=2, \alpha_{12}=3, \alpha_{21}=\alpha_{22}=1, \beta_{11}=2, \beta_{12}=3, \beta_{21}=\beta_{22}=1$. For any $v\in M_{\Q}$, we have $|\beta_{21}|_v=|\beta_{22}|_v=1$. Therefore, \eqref{eqonmod} is verified. Now
\begin{align*}
\log \gcd &(m_1(2^{m_1}3^{m_2}+1) , n_1^2(2^{n_1}3^{n_2}+1))\\&=-\sum_{\nu \in M_K}\log^-\max\{|m_1(2^{m_1}3^{m_2}+1)|_{\nu}, |n_1^2(2^{n_1}3^{n_2}+1)|_{\nu}\}\\&= -\sum_{\nu \in M_K}\min\{0, \log\max\{|m_1(2^{m_1}3^{m_2}+1)|_{\nu}, |n_1^2(2^{n_1}3^{n_2}+1)|_{\nu}\}\}   
\end{align*}
Since $2$ divides both $m_1(2^{m_1}3^{m_2}+1)$ and $n_1^2(2^{n_1}3^{n_2}+1)$ for every 
${\bm {m, n}}\in \N^2$ so
\[\max \{|m_1(2^{m_1}3^{m_2}+1)|_{\nu}, |n_1^2(2^{n_1}3^{n_2}+1)|_{\nu}\}\leq 1/2.\] 
Thus, $\log \gcd (m_1(2^{m_1}3^{m_2}+1), n_1^2(2^{n_1}3^{n_2}+1))>0$ for every tuple ${\bm m}$ and ${\bm n}$.
Hence,
\begin{align*}
\log \gcd (m_1(2^{m_1}3^{m_2}+1), n_1^2(2^{n_1}3^{n_2}+1))>\epsilon \max\{\max({\bm m}), \max({\bm n})\}
\end{align*}
for every ${\bm m}, {\bm n}$ and for appropriate $\epsilon>0$. We see that $U$ and $V$ are not separated. Now consider the case when $m_i=n_i+1$ for $i=1,2$
\begin{align*}
|-m_1+n_1-m_2+n_2|=2=o(\max\{\max({\bm m}), \max({\bm n})\})
\end{align*}
for sufficiently large $\max\{\max({\bm m}), \max({\bm n})\}$.
\end{example}

The torsion-free condition in Theorem \ref{thm1} can be removed. Suppose that there exists a torsion subgroup of $\Gamma$ of order $q$, then the following recurrences 
\[(n_1,\ldots, n_t)\mapsto U(qn_1+r_1,\ldots, qn_t+r_t)\] and 
\[(n_1,\ldots, n_t)\mapsto V(qn_1+r_1,\ldots, qn_t+r_t)\]
have bases of roots that generate a torsion-free multiplicative group for $0\leq r_i\leq q-1, i=1,\ldots, t$. Hence, we obtain the following consequence of Theorem \ref{thm1}. 

\begin{theorem}\label{thm2}
Let $U({\bf m}), V({\bf n})$
be non-degenerate multi-recurrences as in \eqref{eqmul} defined over a number field $K$ such that the set of tuples $(\bm{m}, \bm{n})$ satisfying $U({\bf m})V({\bf n})=0$ is finite. Suppose that for all $v\in M_K$, there exists $i\in \{1, \ldots, r\}$  or $h\in \{1, \ldots, s\}$ with 
\begin{equation*}
|\alpha_{i, j}|_v\geq 1 \text{ or } |\beta_{h, j}|_v\geq 1 \text{ for all } 1\leq j\leq t. 
\end{equation*} 
Let $\epsilon>0$. Then 
\begin{itemize}
\item for ${\bf m}={\bf n}$ if 
\[\log \gcd (U({\bf n}), V({\bf n}))>\epsilon \max({\bf n})\] is valid for all but finitely many $({\bf n}, {\bf n}) \in \N^t\times \N^t$, then all but finitely many such solutions must be of the form $(qn_1+r_1,\ldots, qn_t+r_t)$ with $0\leq r_i\leq q-1, i=1,\ldots, t$ and the corresponding multi-recurrences $ U(qn_1+r_1,\ldots, qn_t+r_t)$ and $ V(qn_1+r_1,\ldots, qn_t+r_t)$ have a non-trivial common factor.
\item  for ${\bf m}\neq {\bf n}$ if $U, V$ are not separated, then the inequality 
\[\log \gcd (U({\bf m}), V({\bf n}))<\epsilon \max \{\max({\bf m}), \max({\bf n})\}\]
is valid for all but finitely many pairs $({\bf m}, {\bf n}) \in \N^t\times \N^t$.
\end{itemize}
\end{theorem}
In Section \ref{sec2}, we present some necessary definitions and some preliminary results. Section \ref{sec3} is devoted to the proofs of the main results.

\section{Preliminaries}\label{sec2}
\subsection{Heights and Schmidt's subspace theorem }
Let $K\subset \mathbb{C}$ be a number field which is Galois over $\mathbb{Q}$ with the Galois group $\mbox{Gal}(K/\mathbb{Q})$. Let $M_K$ be the set of places of $K$ and $M_K^{\infty}$ be the set of all archimedean places of $K$ and $M_K^0 = M_K\setminus M_K^{\infty}$. For each place $w\in M_K$, let $K_w$ denote the completion of the number field $K$ with respect to $w$ and $d(w)=[K_w:\mathbb{Q}_v]$, where $v$ is the restriction  of $w$ to $\mathbb{Q}$. For every $w\in M_K$ whose restriction on $\mathbb{Q}$ is $v$ and $x\in K$, we define the normalized absolute value $|\cdot |_w$ as follows:
$$|x|_w:=|\mbox{Norm}_{K_w/\mathbb{Q}_v}(x)|_v^{{1/[K:\mathbb{Q}]}}.$$
In this notation, we have the product formula
\[\displaystyle\prod_{\omega\in M_K}|x|_\omega=1,\] for all $x\in K^\times$.
Let $S$ be a finite set of places of $K$ containing $M_K^{\infty}$. The ring of $S$-integers is 
\[\mathcal{O}_{K, S} := \{u\in K: |u|_v \leq  1  ~~ \forall v \notin S\}\]
and the group of $S$-units is defined as
\[ \mathcal{O}_{K, S}^{\times} := \{u\in K: |u|_v = 1  ~~ \forall v \notin S\}.\]

The absolute logarithmic Weil height $h(x)$ is defined as
$$
h(x):=\sum_{\omega\in M_K}\log \mbox{ max}\{1,|x|_\omega\} \mbox{ for all } x\in K.
$$
Note that this height is independent of the choice of the number field $K$ containing $x$. For a non-zero vector $\textbf{x} =(x_1,\ldots,x_n)\in K^n$  and for a place $\omega\in M_K$, the absolute value is defined by 
$$
\vert|\textbf{x}\vert|_\omega:=\mbox{max}\{|x_1|_\omega,\ldots,|x_n|_\omega\}.
$$
Moreover, logarithmic height,  $h(\textbf{x})$, is defined by 
$$
h(\textbf{x}):=\sum_{\omega\in M_K}\log \vert|\textbf{x}\vert|_{\omega}.
$$

We also need some additional definitions to prove our results. The height of a polynomial 
\[f(x_1,\ldots,x_n)=\sum_{{\bf i}=(i_1,\ldots, i_n)}a_{{\bf i}}x_1^{i_1}\cdots x_n^{i_n} \in K[x_1,\ldots,x_n]\]
is defined as
\[h(f):=\sum_{\omega\in M_K}\log \max_{{\bf i}}\{|a_{\bf i}|_{\omega}\}.\]
We set
\[\Vert{f}\Vert_\omega:= \max_{{\bf i}}\{|a_{\bf i}|_{\omega}\},\]  for $\omega \in M_K$. The
Weil function for the hyperplane $H \subseteq \mathbb{P}^n(K)$ defined by the linear form 
\[L({\bf x})=a_0x_0+\cdots+a_nx_n\] is given by
\[\lambda_{H,\omega}({\bf x}):=\log \Big (\frac{\Vert\textbf{x} \Vert_\omega \Vert{L}\Vert_\omega}{|a_0x_0+\cdots+a_nx_n|_{\omega}}\Big)\] for ${\bf x}=[x_0:\cdots: x_n]\in \mathbb{P}^n(K)\backslash H$ and $\omega \in M_K$.

\subsection{Moving functions and moving hyperplanes}
Let $\Lambda$ be an infinite index set and $A\subseteq \Lambda$ be a fixed infinite subset. A moving hyperplane indexed by $\Lambda$ over $K$ is a map $H:\Lambda \rightarrow \mathbb{P}^n(K^{\times}),$ defined by $\alpha \rightarrow H(\alpha)$, where $ H(\alpha)$ is determined by the equation of the form
\[a_0(\alpha)x_0+\cdots+a_n(\alpha)x_n=0,\]
and $a_0(\alpha),\ldots, a_n(\alpha) \in K,$ not all zero. Note that $a_0,\ldots, a_n$ are all maps defined over $\Lambda$.
	
More generally, we define a collection of moving polynomials, $f_i(\alpha)$ indexed by $\Lambda$, for $i=1,\ldots, q$, of degree $d_i$ as 
\[f_i(\alpha)=\sum_{{\bf i}\in \mathcal{I}_{d_i}}a_{i,{\bf i}}(\alpha)x_1^{i_1}\cdots x_{n_i}^{i_{n_i}} \in K[x_1,\ldots,x_{n_i}],\]
where $\mathcal{I}_{d_i}$ is the set containing all monomials in $x_1,\ldots, x_{n_i}$ of degree less than or equal to $d_i$.

We also need the concept of moving points. For $i=1,\ldots, n$, consider a collection of maps $x_i:\Lambda \rightarrow K$ such that for all $\alpha \in \Lambda$, at least one $x_i(\alpha)\neq 0$. Such maps define moving points 
\[{\bf x}(\alpha)=[x_0(\alpha):\cdots :x_n(\alpha)] \in \mathbb{P}^n(K)\] for each $\alpha \in \Lambda$.

Fix a collection of moving polynomials $f_{\alpha}(x)\in K[x_1,\ldots,x_n]$, with coefficients indexed by $\alpha \in \Lambda$, together with a sequence of maps $u_i:\Lambda \rightarrow \mathcal{O}_{K, S}^{\times}$ for $i=1,\ldots, n$. We say that the polynomials $f_{\alpha}$ have slow growth with respect to the moving points 
\[{\bf u}(\alpha):=(u_1(\alpha), \ldots, u_n(\alpha)) \in \mathbb{G}_{m}^n(\mathcal{O}_{K, S})\] if 
\[h(f_{\alpha})=o\Big(\max_{1\leq i\leq n}h(u_i(\alpha))\Big)\] for each $\alpha \in \Lambda$.

The following theorem is a key result in our proofs.
\begin{theorem}[\cite{Grieve2020}, Theorem 3.1]\label{thm2.3}
Let $K$ be a number field and let $S$ be a finite set of places of $K$ containing the archimedean ones. Consider a sequence of maps 
$u_1, \ldots, u_n:\Lambda \rightarrow \mathcal{O}_{K, S}^{\times}$. Let $f_{\alpha}(x)$ and $g_{\alpha}(x)$ be coprime moving polynomials in $K[x_1,\ldots, x_n]$ indexed by a fixed infinite set $\Lambda$ and their degrees $\deg f_{\alpha}$ and $\deg g_{\alpha}$ are positive constants independent of $\alpha \in \Lambda$. Also, assume that both these moving polynomials have slow growth with respect to the moving points 
\[{\bf u}(\alpha)=(u_1(\alpha), \ldots, u_n(\alpha))\in \mathbb{G}_{m}^n(\mathcal{O}_{K, S})\] for all $\alpha \in \Lambda$. If $\epsilon>0$, then either 
\begin{enumerate}[label=\roman*)]
\item there exists an infinite index subset $A\subseteq \Lambda$ such that 
\[-\sum_{v\notin  S}\log^-\max\{|f_{\alpha}({\bf u}(\alpha))|_v, |g_{\alpha}({\bf u}(\alpha))|_v\}<\epsilon \max_{1\leq i\leq n}h(u_i(\alpha)).\] 
for all $\alpha \in A$; or
\item there exists a finite union of proper algebraic subgroups $Z$ of $\mathbb{G}_{m}^n$ together with a map 
\[{\bf c}:\Lambda \rightarrow K^{\times},\] with 
\[h({\bf c}(\alpha))=o\Big(\max_{1\leq i\leq n}h(u_i(\alpha))\Big)\] such that $(u_1(\alpha), \ldots, u_n(\alpha))$ is contained in $Z$ translated by the ${\bf c}(\alpha)$ for all $\alpha \in \Lambda$.
\end{enumerate}
\end{theorem}
We adopt the following lemma from \cite{Grieve2020} to prove our result for case ${\bf m}\neq {\bf n}$.
\begin{lemma}[\cite{Grieve2020}, Lemma 3.4]\label{lemmagcd}
Let $K$ be a number field, $S$ be a finite set of absolute values of $K$ containing the archimedean ones. Let ${\bf u}=[u_0:\cdots:u_n]$, where $u_0,\ldots, u_n: \Lambda \rightarrow  \mathcal{O}_{K, S}^{\times}$ is a sequence of maps. Let $H_{\alpha} \subset \mathbb{P}^n$ be a collection of moving hyperplanes defined by the linear forms $L_{\alpha}(x)\in K[x_0,\ldots, x_n]$ and with coefficients indexed by $\alpha \in \Lambda$. Assume that $h(L_{\alpha})=o(h({\bf u(\alpha)}))$ for all $\alpha \in \Lambda$. Let $\epsilon >0$. Then either
\begin{enumerate}[label=\roman*)]
\item there exists an infinite index subset $A\subseteq \Lambda$ such that
\[\sum_{\nu \in S}\lambda_{H_{\alpha},\nu}({\bf u}(\alpha))<\epsilon h(({\bf u}(\alpha)))\] for all $\alpha \in A$; or
\item there exists an infinite index subset $A\subseteq \Lambda$ and indices $i, j$ with $0\leq i\neq j \leq n$, such that
\[h(u_i(\alpha)/u_j(\alpha))=o(h({\bf u}(\alpha)))\] for all $\alpha \in A$.
\end{enumerate}
\end{lemma}
The next lemma gives the linear independence of polynomial exponential functions.
\begin{lemma}\label{lem:linear-independence}
Let $K$ be a field of characteristic zero. Let $t,r\geq 1$ be integers and let
$\bm{\alpha}_1,\ldots,\bm{\alpha}_r \in (K^\times)^t$
be distinct, where
$\bm{\alpha}_i=
(\alpha_{i1},\ldots,\alpha_{it})$.
If $P_1,\ldots,P_r\in K[X_1,\ldots,X_t]$ satisfy
\begin{equation}\label{eq:lin-ind}
\sum_{i=1}^r
P_i(\mathbf n)\alpha_{i1}^{n_1}\cdots\alpha_{it}^{n_t}=0
\end{equation}
for every $\mathbf n=(n_1,\ldots,n_t)\in\mathbb N_0^t$, then $P_1=\cdots=P_r=0$.
\end{lemma}

\begin{proof}
We use induction on $t$ to prove this lemma. Suppose that
\begin{equation}\label{eq2.2v2}
  \sum_{i=1}^rP_i(n)\alpha_i^n=0\qquad(n\geq0), 
\end{equation}
where $\alpha_i$ are distinct nonzero elements of $K$ and $P_i\in K[X]$.
Let	$d_i=\deg P_i$. Consider the shift operator $E$ defined by $(Ef)(n)=f(n+1)$ for some function $f$.
For a fixed $j$, we have
\[(E-\alpha_j)\left(P(n)\alpha^n\right)=\alpha^{n+1}P(n+1)-\alpha_j\alpha^nP(n).\]
In particular, for $\alpha=\alpha_j$,
\[(E-\alpha_j)\left(P(n)\alpha_j^n\right)=\alpha_j^{n+1}\bigl(P(n+1)-P(n)\bigr),\]
whose polynomial coefficient has degree strictly smaller than $\deg P$ whenever $P\neq0$.
	
On the other hand, if $\alpha\neq\alpha_j$, then
\[(E-\alpha_j)\left(P(n)\alpha^n\right)=\alpha^n\bigl(\alpha P(n+1)-\alpha_jP(n)\bigr),\]
whose polynomial coefficient has the same degree as $P$. Let $L_i=\prod_{j\neq i}(E-\alpha_{j})^{d_j+1}$ for $i=1,\ldots, r$. Applying $L_i$ on \eqref{eq2.2v2} gives $P_i=0$. Since $i$ is arbitrary, we can conclude that
\[P_1=\cdots=P_r=0.\]
Hence, the result is true for $t=1$. Now, assume that the result holds for $t-1$ variables. We set $\mathbf m=(n_1,\ldots,n_{t-1})$ and consider $t$-variables
$\mathbf n=(\mathbf m,n_t)$.
Then \eqref{eq:lin-ind} can be written as
\begin{equation}\label{eq:induction-t}
\sum_{i=1}^rP_i(\mathbf m,n_t)\left(\prod_{j=1}^{t-1}\alpha_{ij}^{n_j}\right)\alpha_{it}^{n_t}=0.
\end{equation}
Let $\lambda_1,\ldots,\lambda_q$ be the distinct values occurring among the bases $\alpha_{1t},\ldots,\alpha_{rt}$.
For each $k$, define
\[I_k=\{i:\alpha_{it}=\lambda_k\}.\]
Then \eqref{eq:induction-t} can be written as
\[\sum_{k=1}^q\left(\sum_{i\in I_k}P_i(\mathbf m,n_t)\prod_{j=1}^{t-1}\alpha_{ij}^{n_j}\right)\lambda_k^{n_t}=0.\tag{\ref{eq:induction-t}$'$}\]
	
For fixed $\mathbf m\in\mathbb N_0^{t-1}$, the expression in parentheses is a polynomial in $n_t$. Hence, by the one-variable case, for every $k$ we have
\begin{equation}\label{eqlinear}
\sum_{i\in I_k}P_i(\mathbf m,n_t)\prod_{j=1}^{t-1}\alpha_{ij}^{n_j}=0,    
\end{equation}
for all $\mathbf m\in\mathbb N_0^{t-1}, n_t\in\mathbb N_0.$ We write
\[P_i(X_1,\ldots,X_t)=\sum_{h=0}^{d_i}P_{i,h}(X_1,\ldots,X_{t-1})X_t^h\]
and then substituting this into \eqref{eqlinear} and comparing the coefficients of powers of $n_t$ gives, for every $h$,
\begin{equation}\label{eq:coeff} 
\sum_{i\in I_k}P_{i,h}(\mathbf m)\prod_{j=1}^{t-1}\alpha_{ij}^{n_j}=0.
\end{equation}
For $i\in I_k$, the $(t-1)$-tuples
$(\alpha_{i1},\ldots,\alpha_{i,t-1})$ are distinct whenever the full $t$-tuples $\bm{ \alpha}_i$
are distinct, and the corresponding terms have been combined so that identical exponential vectors occur only once. Therefore, by the induction hypothesis, we obtain
$P_{i,h}=0$ for every $i$ and $h$. Hence
$P_i=0, (1\leq i\leq r)$.
This completes the induction and proves the lemma.
\end{proof}

The following lemma says that the divisibility properties of multi-recurrence sequences, such as co-primality, can be understood in the same sense as in the ring $\C[X_1,\ldots, X_t, T_{11}^{\pm}, \ldots, T_{1t}^{\pm}, \ldots, T_{r1}^{\pm}, \ldots, T_{rt}^{\pm}]$.

\begin{lemma}\label{lem2.2}
Let $\Gamma \subset \C^{\times}$ be a torsion-free multiplicative subgroup of rank $r\geq 1$. The ring of multi-recurrences whose roots have bases belonging to $\Gamma$ is isomorphic to the ring 
\[\C[X_1,\ldots, X_t, T_{11}^{\pm}, \ldots, T_{1t}^{\pm}, \ldots, T_{r1}^{\pm}, \ldots, T_{rt}^{\pm}].\]
In particular, it is a unique factorisation domain.
\end{lemma}	

\begin{proof}
Since $\Gamma$ has rank $r$, let $\beta_1,\ldots, \beta_r$ be a basis for $\Gamma$. Clearly, $\beta_1,\ldots, \beta_r$ are multiplicatively independent. Any base of $\bm{ \alpha}_i$ lying in $\Gamma$ can be written as the product of powers of $\beta_i$'s and hence ${\bm \alpha}_i=(\alpha_{i1},\ldots, \alpha_{it})\in \Gamma^t$. Since $\Gamma$ is a torsion-free group of rank $r$, then by the fundamental theorem of finitely generated abelian groups, we have $\Gamma \cong \Z^r$. Let $\bm{\beta}_{11}=(\beta_1,1,\ldots, 1), \ldots, \bm{\beta}_{r1}=(\beta_r,1,\ldots, 1), \ldots, \bm{\beta}_{1t}=(1, 1,\ldots, \beta_1), \ldots, \bm{\beta}_{rt}=(1, 1,\ldots, \beta_r)$  be the fundamental vectors of $\Gamma^t$. Associate to each variable $T_{ij} (i=1,\ldots,r; \hspace{0.1cm} j=1,\ldots, t)$ the exponential function \[(n_1,\ldots, n_t) \mapsto \bm{\beta}_{ij}^{\bm{n}}\] and to each $X_j (j=1,\ldots, t)$ the function $(n_1,\ldots, n_t)\mapsto n_j$. The surjectivity of such a map follows from the definition itself. Lemma \ref{lem:linear-independence} gives that the kernel of such a map is trivial, which proves the injectivity condition. Hence, this map is an isomorphism from the ring \[\C[X_1,\ldots, X_t, T_{11}^{\pm}, \ldots, T_{1t}^{\pm}, \ldots, T_{r1}^{\pm}, \ldots, T_{rt}^{\pm}]\] to the ring of multi-recurrences whose bases for roots belong to $\Gamma$. 
\end{proof}
To illustrate the structure of the above ring, we provide the following example. Let $\Gamma=\langle2,3\rangle$. 
Consider the multi-recurrence $U(m_1,m_2)=(m_1+2m_2+1)6^{m_1}2^{m_2}$. Since $T_{11}$ corresponds to the function $f_{11}$ which maps $(m_1, m_2)$ to $2^{m_1}$, $T_{21}$ corresponds to the function $f_{21}$ which maps $(m_1, m_2)$ to $3^{m_1}$, $T_{12}$ corresponds to the function $f_{12}$ which maps $(m_1, m_2)$ to $2^{m_2}$, $T_{22}$ corresponds to the function $f_{22}$ which maps $(m_1, m_2)$ to $3^{m_2}$, $X_1$ maps $(m_1, m_2)$ to $m_1$ and $X_2$ maps $(m_1, m_2)$ to $m_2$. Thus, the element from the ring of multi-recurrences corresponding to the given $U$ is the polynomial $(X_1+2X_2+1)T_{11}T_{21}T_{12}$.

\section{Proof of Main Results}\label{sec3}
We prove the following lemma, which is an analogous result of \cite[Lemma 4.1]{Grieve2020} in the case of multi-recurrences.
\begin{lemma}\label{lemma3.1}
Let 
\[U({\bf n})= \sum_{i=1}^r u_i(n_1,\ldots, n_t)\alpha_{i1}^{n_1}\cdots \alpha_{it}^{n_t}\] 
be a non-degenerate algebraic multi-recurrence sequence defined over a number field $K$ such that the set of ${\bf n}$ such that $U({\bf n})=0$ is finite. Let $v\in M_K$ be such that, there exists $i\in \{1, \ldots,r\}$ with 
\begin{equation}\label{eqmod}
|\alpha_{i, j}|_v\geq 1, \text{ for all } 1\leq j\leq t. 
\end{equation} 
Let $\epsilon>0$. Then 
\begin{equation}\label{eq3.1}
-\log^-|U({\bf n})|_v<\epsilon \max({\bf n})    
\end{equation}
for all but finitely many ${\bf n}\in \N^t$.
\end{lemma}
\begin{proof}
It suffices to show that for any infinite subset $\Lambda$ of $\N^t$, there are infinitely many ${\bf n} \in \Lambda$ such that \eqref{eq3.1} holds. This leads to a contradiction if the number of ${\bf n} \in \N^t$ such that \eqref{eq3.1} fails is infinite. We let $S$ be a finite set of places of $K$, including archimedean places, such that the bases for the roots of $U({\bf n})$ are $S$-units.
We first consider the case $r=1$. That is, 
\[U({\bf n})= u_1({\bf n})\alpha_{11}^{n_1}\cdots \alpha_{1t}^{n_t}\] 
with the assumption that $|\alpha_{1, j}|_v\geq 1$ for all $1\leq j \leq t$. We prove that for sufficiently large values of $\max({\bf n})$, $-\log^-|U({\bf n})|_v=0$. By definition 
\[\log^-|U({\bf n})|_v=\min \{0, \log|U({\bf n})|_v\}.\]
Using the fact that $|\alpha_{1, j}|_v\geq 1$ for all $1\leq j \leq t$, we have
\[\log|U({\bf n})|_v=\log|u_1({\bf n})|_{\nu}+ {n_1}\log |\alpha_{11}|_{\nu}+\cdots+n_t\log|\alpha_{1t}|_{\nu}.\]
If $\log|u_1({\bf n})|_{\nu}>0$, then $\log|U({\bf n})|_v>0$ and hence $-\log^-|U({\bf n})|_v=0$.
So, in this case,  
\[-\log^-|U({\bf n})|_v=0<\epsilon \max({\bf n})\] for every ${\bf n}$.
Now, consider the case $\log|u_1({\bf n})|_{\nu}<0$. Suppose $\nu$ is archimedean, then $|U({\bf n})|=|u_1({\bf n})||\alpha_{11}^{n_1}\cdots \alpha_{1t}^{n_t}|$. Since $|\alpha_{11}^{n_1}\cdots \alpha_{1t}^{n_t}|>1$, we may choose ${\bm n}$ such that $|U({\bf n})|>1$. So if ${\nu}$ is archimedean, $-\log^-|U({\bf n})|_v=0<-\log^-|u_1({\bf n})|_v$ for sufficiently large values of $\max({\bf n})$. In a similar way, if $\nu$ is non-archimedean then for large values of $\max({\bf n})$, we get $|U({\bf n})|_{\nu}>1$ and hence, $\log^-|U({\bf n})|_v=0$. Since $u_1({\bf n})$ is a multivariable polynomial, for any $v\in M_K$, we have $-\log^-|u_1({\bf n})|_{\nu}<\epsilon \max({\bf n})$ for sufficiently large values of $\max({\bf n})$. Hence, in all cases we get 
\[-\log^-|U({\bf n})|_v<-\log^-|u_1({\bf n})|_v<\epsilon \max({\bf n})\]
for sufficiently large values of $\max({\bf n})$. Thus, we assume that $r\geq2$.

Consider the moving hyperplane $H_{\bf n}\in \mathbb{P}^{r-1}$ defined by 
\[u_1({\bf n})x_1+\cdots+u_r({\bf n})x_r=0\]
for ${\bf n}\in \N^t$. Also, consider the moving points 
\[\alpha({\bf n})=[\bm{\alpha}_1^{\bf n}:\cdots:\bm{\alpha}_r^{\bf n}]:\N^t\rightarrow \mathbb{P}^{r-1}(K).\]
Since, by our assumption, $U({\bf n})$ is non-degenerate, and $\bm{\alpha}_i^{\bf n}$ are $S$-units  for $i=1,\ldots, r$ , we have
\[h(\alpha({\bf n}))=n_1c_1+\cdots+n_tc_t\]
for some constants $c_i\geq 0$ and not all zero. Also, 
$h(H_{\bf n}(\alpha({\bf n})))=o(\log \max ({\bf n}))$.
Therefore, 
$h(H_{\bf n})=o(h(\alpha({\bf n})))$. We apply the Lemma \ref{lemmagcd} to the infinite subset $\Lambda$. Since $U({\bf n})$ is non-degenerate, 
$h(\bm{\alpha}_i^{\bf n}/\bm{\alpha}_j^{\bf n})$ and $h(\alpha({\bf n})$ have same growth for every $i,j$. Hence, Lemma \ref{lemmagcd}(ii) cannot occur. By Lemma \ref{lemmagcd}(i), 
\begin{equation}\label{eq3.2}
\lambda_{H_{\bf n},\nu}(\alpha({\bf n}))<\epsilon h(\alpha({\bf n}))    
\end{equation}
for infinitely many ${\bf n}\in \Lambda$.
By definition, we have 
\begin{align}\label{eq3.3}
\begin{split}
\lambda_{H_{\bf n},\nu}(\alpha({\bf n}))&=\log \Big (\frac{\Vert\alpha({\bf n}))\Vert_\nu \Vert{H_{\bf n}}\Vert_\nu}{|u_1({\bf n})\bm{\alpha}_1^{\bf n}+\cdots+u_s({\bf n})\bm{\alpha}_s^{\bf n}|_{\nu}}\Big)\\&
=\log \max_{i}|\bm{\alpha}_i^{\bf n}|_{\nu}+\log \max_{i}|u_i({\bf n})|_{\nu}-\log |U({\bf n})|_{\nu}.    
\end{split}
\end{align} 

Suppose that $\log |U({\bf n})|_{\nu}<0$, then 
\[-\log^-|U({\bf n})|_{\nu}=-\log |U({\bf n})|_{\nu}.\]
Now using \eqref{eqmod} in \eqref{eq3.3}, we get
\begin{align*}
-\log^-|U({\bf n})|_{\nu}-\lambda_{H_{\bf n},\nu}(\alpha({\bf n}))&=-\log \max_{i}|\bm{\alpha}_i^{\bf n}|_{\nu}-\log \max_{i}|u_i({\bf n})|_{\nu}\\&\leq -\log \max_{i}|u_i({\bf n})|_{\nu}.    
\end{align*}
Since, by assumption, we have the set of ${\bf n}$ such that $U({\bf n})=0$ is finite, there exist at most finitely many ${\bf n}$ such that $u_i({\bf n})=0$. Now for all ${\bf n}$ with $u_i({\bf n})\neq 0$, we have 
\[-\log ^-|u_i({\bf n})|_{\nu}=o(\log \max({\bf n})).\]
Hence, by \eqref{eq3.2}
\begin{equation}\label{eqfinal}
-\log^-|U({\bf n})|_{\nu} \leq o(\log \max({\bf n}))+\lambda_{H_{\bf n},\nu}(\alpha({\bf n}))<\epsilon \max({\bf n}).    
\end{equation}
For $\log |U({\bf n})|_{\nu}\geq 0$, we have  $-\log^-|U({\bf n})|_{\nu}=0$, the inequality \eqref{eqfinal} is trivially true.
This completes the proof.
    
\end{proof}
We need the following proposition, which is analogous to \cite[Proposition 4.2]{Grieve2020}. 
\begin{proposition}\label{prop3.1}
Let $f_1, f_2 \in K[x_1,\ldots, x_t, y_1,\ldots, y_{rt}]$ be coprime polynomials and assume that $f_1$ has a positive degree in at least one of the variables $y_i$, and that $f_2$ has a positive degree in at least one of the variables $y_j$. Then, the polynomials $f_1(n_1,\ldots, n_t), f_2(n_1,\ldots, n_t)\in K[y_1,\ldots, y_{rt}]$ are coprime for all $(n_1,\ldots, n_t)$ outside a proper algebraic subset of $K^t$.   
\end{proposition}
\begin{proof}
The proof follows by proceeding in the same lines as in \cite[Proposition 4.2]{Grieve2020}. Finally, we find that the exception set is an algebraic subset where the non-constant common factor vanishes.
\end{proof}
To establish Theorem \ref{thm1}, we need the following theorem.
\begin{theorem}\label{thm3.2}
Let $K$ be a number field, $S$ be a finite set of places of $K$ containing the archimedean ones. Let 
$U({\bf m})=\sum_{i=1}^k u_i({\bf m})\bm{\alpha}_{i}^{\bf m}$ and 
$V({\bf n})= \sum_{i=1}^s v_i({\bf n})\bm{\beta}_{i}^{\bf n}$ be non-degenerate algebraic multi-recurrence sequences as in \eqref{eqmul} defined over $K$ such that their bases for roots are in $\mathcal{O}_{K, S}^{\times}$ and together generate a torsion-free multiplicative group $\Gamma$. Also, assume that the set of tuples $\bm{m}, \bm{n}$ satisfying $U({\bf m})V({\bf n})=0$ is finite. Let $\epsilon>0$ and consider the inequality
\begin{equation}\label{eq3.4}
\sum_{v\notin S}-\log^-\max\{|U({\bf m})|_v, |V({\bf n})|_v\}>\epsilon \max\{\max({\bf m}),\max({\bf n})\}    
\end{equation}
for pairs $({\bf m,n}) \in \N^t\times \N^t$. Then
\begin{enumerate}[label=\roman*)]
\item for ${\bf m}={\bf n}$ if \eqref{eq3.4} is valid for all but finitely many $({\bf n}, {\bf n}) \in \N^t\times \N^t$, then $U$ and $V$ have a non-trivial common factor in the ring of multi-recurrences $R_{\Gamma}$.
\item  for ${\bf m}\neq {\bf n}$ if \eqref{eq3.4} is valid for all but finitely many $({\bf m}, {\bf n}) \in \N^t\times \N^t$, then the multi-recurrences $U$ and $V$ are not separated. Furthermore, for any infinite set of tuples $({\bf m}, {\bf n}) \in \N^t\times \N^t$ satisfying \eqref{eq3.4}, there exist finitely many sets of integers 
\[(a_1, \dots, a_t, b_1,\ldots, b_t)\in \Z^{2t}\]
such that 
\[|m_1a_1+n_1b_1+\cdots+m_ta_t+n_tb_t|=o(\max \{\max({\bf m}), \max({\bf n})\})\]
for sufficiently large $\max({\bf m})$ or $\max({\bf n})$.
\end{enumerate}
\end{theorem}
\begin{proof}
Let $\Gamma$ be the torsion-free group of rank $r$ generated by the bases for the roots of $U({\bf n})$ and $V({\bf n})$. Let $\gamma_1,\ldots, \gamma_r$ be the multiplicatively independent generators for $\Gamma$. Denote the Laurent polynomials corresponding to $U, V$ by $f, g$, respectively. Then we have 
\[f, g \in K[x_1,\ldots, x_t, T_{11}^{\pm},\ldots,T_{1t}^{\pm}, \ldots, T_{r1}^{\pm},\ldots, T_{rt}^{\pm}].\]
By multiplying suitable powers of variables, we may eliminate variables involving negative powers as 
\begin{align}\label{eq3.5}
 \begin{split}
&f(x_1,\ldots, x_t, T_{11}^{\pm},\ldots,T_{1t}^{\pm}, \ldots, T_{r1}^{\pm},\ldots, T_{rt}^{\pm})\\&=T_{11}^{i_{11}}\cdots T_{1t}^{i_{1t}} \cdots T_{r1}^{i_{r1}}\cdots T_{rt}^{i_{rt}}f_0(x_1,\ldots, x_t, T_{11},\ldots,T_{1t}, \ldots, T_{r1},\ldots, T_{rt})\\& \text{ and }\\&  g(x_1,\ldots, x_t, T_{11}^{\pm},\ldots,T_{1t}^{\pm}, \ldots, T_{r1}^{\pm},\ldots, T_{rt}^{\pm})\\&=T_{11}^{j_{11}}\cdots T_{1t}^{j_{1t}} \cdots T_{r1}^{j_{r1}}\cdots T_{rt}^{j_{rt}}g_0(x_1,\ldots, x_t, T_{11},\ldots,T_{1t}, \ldots, T_{r1},\ldots, T_{rt})   
\end{split}   
\end{align}
where $i_{11},\ldots, i_{1t},j_{1t},\ldots j_{1t} \in \Z_{\geq 0}$ and where
\[f_0, g_0 \in K[x_1,\ldots, x_t][T_{11},\ldots,T_{1t}, \ldots, T_{r1},\ldots, T_{rt}],\] with $T_{ij} \nmid f_0g_0$ for $i=1,\ldots, r$ and $j=1,\ldots, t$.

Let $U_0, V_0$ be the multi-recurrences corresponding to the polynomials $f_0, g_0$, respectively. We have bases for roots, $\alpha_{i1},\ldots, \alpha_{it},\beta_{i1},\ldots, \beta_{it}$ for $i=1,\ldots, r$ are elements of $\Gamma$. Hence, any $\alpha_{ij}, \beta_{ij}$ can be written as a product of the powers of the generators $\gamma_i$ for $i=1,\ldots, r$. As in the Lemma \ref{lem2.2}, the variable $T_{ij}$ corresponds to the element $\gamma_i^{n_j}$ in the ring of multi-recurrences. Thus, using \eqref{eq3.5},
\begin{equation}\label{eq3.6}
U({\bf n})=(\gamma_1^{n_1})^{i_{11}}\cdots (\gamma_1^{n_t})^{i_{1t}}\cdots (\gamma_r^{n_1})^{i_{r1}}\cdots (\gamma_r^{n_t})^{i_{rt}}U_0({\bf n})
\end{equation}
and 
\begin{equation}\label{eq3.6a}
   V({\bf n})=(\gamma_1^{n_1})^{j_{11}}\cdots (\gamma_1^{n_t})^{j_{1t}}\cdots (\gamma_r^{n_1})^{j_{r1}}\cdots (\gamma_r^{n_t})^{j_{rt}}V_0({\bf n}). 
\end{equation}
Since $\gamma_i, i=1,\ldots, r$ are $S$-units, from \eqref{eq3.6} and \eqref{eq3.6a}, we have for $v\notin S$,
\begin{align}
\begin{split}
\log^-\max\{|U({\bf m})|_v, |V({\bf n})|_v\}&=\min \{0, \log\max\{|U({\bf m})|_v, |V({\bf n})|_v\}\}\\&=\min \{0, \log\max\{|U_0({\bf m})|_v, |V_0({\bf n})|_v\} \}.     
\end{split} 
\end{align}
Hence,
\begin{align*}
\sum_{v\notin S}-\log^-\max\{|U({\bf m})|_v, &|V({\bf n})|_v\}\\&=\sum_{v\notin S}-\log^-\max\{|U_0({\bf m})|_v, |V_0({\bf n})|_v\}.    
\end{align*}
So in inequality \eqref{eq3.4}, without loss of generality, we may assume that $f, g \in K[x_1,\ldots, x_t, T_{11},\ldots,T_{1t}, \ldots, T_{r1},\ldots, T_{rt}]$ and $T_{ij} \nmid fg$ for $i=1,\ldots, r$ and $j=1,\ldots, t$ by replacing $U$ and $V$ by $U_0$ and $V_0$, respectively.
First, we consider the case ${\bf m}={\bf n}$. 
By assumption, we have
\begin{equation}\label{eq3.8}
\sum_{v\notin S}-\log^-\max\{|U({\bf n})|_v, |V({\bf n})|_v\}>\epsilon \max({\bf n})    
\end{equation}
for all but finitely many pairs $({\bf n, n})$. Suppose, on the contrary, that $U$and $V$ are coprime in $R_{\Gamma}$. Then 
\[f, g \in K[x_1,\ldots, x_t, T_{11}^{\pm},\ldots,T_{1t}^{\pm}, \ldots, T_{r1}^{\pm},\ldots, T_{rt}^{\pm}]\] are coprime polynomials. Using Proposition \ref{prop3.1},
\begin{equation}\label{eq3.9}
  f(n_1,\ldots, n_t, T_{11}, \ldots,T_{1t}, \ldots, T_{r1},\ldots, T_{rt})  
\end{equation}
and \begin{equation}\label{eq3.9a}
  g(n_1,\ldots, n_t, T_{11}, \ldots,T_{1t}, \ldots, T_{r1},\ldots, T_{rt})  
\end{equation}    
are coprime polynomials in $K[T_{11}, \ldots,T_{1t}, \ldots, T_{r1},\ldots, T_{rt}]$ for all $({\bf n, n})$ outside a proper algebraic subset of $K^t$. We denote $\Lambda$ to be the set of $({\bf n, n})$ where $f, g$ in \eqref{eq3.9} and \eqref{eq3.9a} are coprime.

Consider the collection of maps
\begin{equation}\label{eq3.10}
q_{i,j}:\Lambda \rightarrow K    
\end{equation} defined by $q_{i,j}(n_1,\ldots, n_t)=\gamma_i^{n_j}$. Set the moving points for each ${\bf n}\in \N^t$ by 
${\bf q}({\bf n})=(q_{1,1}({\bf n}),\ldots, q_{r,t}({\bf n}))$.
Consider the height of $q_{i,j}$
\[h(q_{i,j}({\bf n}))=h(\gamma_i^{n_j})=|n_i|h(\gamma_i).\]
It is clear that $h(f)\ll\log \max({\bf n})$.
Hence,
$h(f)=o(\max_{i, j} h(q_{i,j}({\bf n})))$ for each $({\bf n}, {\bf n})\in \Lambda$. Thus, the moving polynomials $f, g$ in \eqref{eq3.9} and \eqref{eq3.9a} have slow growth with respect to the moving point ${\bf q}({\bf n})$. Now we apply Theorem \ref{thm2.3} to the moving polynomials 
\[f, g \in K[T_{11}, \ldots,T_{1t}, \ldots, T_{r1},\ldots, T_{rt}]\] for $\epsilon_0=\frac{\epsilon}{\max_{1\leq i\leq r}{h(\gamma_i)}}$. 

We observe that the conclusions of Theorem \ref{thm2.3}(ii) cannot hold. Hence, using Theorem \ref{thm2.3}(i),
\begin{align}
\begin{split}
-\sum_{v\notin S}\log^-\max\{|f(n_1,\ldots, n_t, q_{1,1}^{n_1},& \ldots, q_{r,t}^{n_t})|_v, |g(n_1,\ldots, n_t, q_{1,1}^{n_1}, \ldots, q_{r,t}^{n_t})|_v\}\\&<\epsilon_0 \max_{1\leq i\leq r, 1\leq j\leq t}h(q_{i,j}({\bf n}))<\epsilon \max({\bf n}).    
\end{split}   
\end{align} 
for all $({\bf n, n})\in \Lambda$, which is a contradiction to our assumption $\eqref{eq3.8}$. Thus, $U, V$ cannot be coprime in $R_{\Gamma}$. This completes the proof for ${\bf m}={\bf n}$.

Next, consider the case ${\bf m}\neq {\bf n}$. We define polynomials 
\[\bar{f}, \bar{g} \in K[x_1,\ldots, x_t, x'_1,\ldots, x'_t, y_1,\ldots, y_{2rt}]\] with the condition that 
\begin{equation*}
\bar{f}(x_1,\ldots, x_t, x'_1,\ldots, x'_t, y_1,\ldots, y_{2rt})=f(x_1,\ldots, x_t, y_1,\ldots, y_{rt})    
\end{equation*}
and
\begin{equation*}
\bar{g}(x_1,\ldots, x_t, x'_1,\ldots, x'_t, y_1,\ldots, y_{2rt})=g(x'_1,\ldots, x'_t, y_{rt+1},\ldots, y_{2rt}).     
\end{equation*}
Note that $\bar{f}$ and $\bar{g}$ have no variable in common, so it is clear that for all but finitely many 
${\bf m}=(m_1,\ldots, m_t), {\bf n}=(n_1,\ldots, n_t)$ in $\N^t$, 
\begin{equation}\label{eq3.13}
\bar{f}(m_1,\ldots, m_t, n_1,\ldots, n_t, T_{11},\ldots, T_{2rt})
\end{equation}
and
\begin{equation}\label{eq3.13a}
\bar{g}(m_1,\ldots, m_t, n_1,\ldots, n_t, T_{11},\ldots, T_{2rt})    
\end{equation}
are coprime in $K[T_{11},\ldots, T_{2rt}]$. 

Using \eqref{eq3.10}, for ${\bf m}=(m_1,\ldots, m_t), {\bf n}=(n_1,\ldots, n_t)$ in $\N^t$, we define the moving points
\begin{align*}
\bar{{\bf q}}({\bf m}, {\bf n})=&(q_{1,1}({\bf m}), \ldots, q_{r,1}({\bf m}),\ldots, q_{1,t}({\bf m}),\ldots, q_{r,t}({\bf m}), q_{1,1}({\bf n}), \\&\ldots, q_{r,1}({\bf n}), \ldots, q_{1,t}({\bf n}),\ldots, q_{r,t}({\bf n})).  
\end{align*}
By assumption (ii), \eqref{eq3.4} holds for all but finitely many $({\bf m}, {\bf n})$. We choose an infinite subset of these pairs as $\Lambda_0$. Also, we may choose $\Lambda_0$ so that both polynomials $\bar{f}$ and $\bar{g}$ are coprime for all $({\bf m}, {\bf n}) \in \Lambda_0$. Now we apply Theorem \ref{thm2.3} to moving polynomials $\bar{f}$ and $\bar{g}$ in \eqref{eq3.13} and \eqref{eq3.13a}. By our assumption, Theorem \ref{thm2.3}(i) does not hold. Hence, by Theorem \ref{thm2.3}(ii), there exists a finite union of proper algebraic subgroups $Z$ of $ G_{m}^{2rt}$ with coordinates $(Z_1, \ldots, Z_{2rt})$ together with a map 
\[{\bf c}:\Lambda_0 \rightarrow K^{\times},\] with 
$h({\bf c}({\bf m}, {\bf n}))=o\Big(\max\{\max({\bf m}), \max({\bf n})\}\Big)$ such that $\bar{{\bf q}}({\bf m}, {\bf n})\subset {\bf c}({\bf m}, {\bf n})Z$ for all $({\bf m}, {\bf n}) \in \Lambda_0$. Hence,
\begin{align*}
\bar{{\bf q}}({\bf m}, {\bf n})&=(\gamma_1^{m_1},\ldots, \gamma_r^{m_1},\ldots, \gamma_1^{m_t},\ldots, \gamma_r^{m_t}, \gamma_1^{n_1},\ldots, \gamma_r^{n_1},\ldots, \gamma_1^{n_t},\ldots, \gamma_r^{n_t})\\&= ({\bf c}({\bf m}, {\bf n})Z_1,\ldots, {\bf c}({\bf m}, {\bf n})Z_{2rt}).    
\end{align*}

Since $\gamma_1,\ldots, \gamma_r$ are multiplicatively independent, $Z$ must be a finite union of  proper algebraic subgroups of $ G_{m}^{2rt}$ that are of the form
\begin{equation}\label{eq3.14}
\prod_{j=1}^{t}(x_{i, j})^{a_{j}} (x_{i,t+j})^{b_{j}}=1    
\end{equation}
for $i=1,\ldots, r$ and 
non-zero integers $a_1,\ldots, a_{t}, b_1,\ldots, b_{t}$. We find that there exist infinitely many $({\bf m}, {\bf n})\in \Lambda_0$ such that 
\[\gamma_i^{m_1a_1+n_1b_1+m_2a_{2}+n_2b_{2}+\cdots+ m_ta_{t}+n_tb_{t}}={\bf c}({\bf m}, {\bf n})\] for $i=1,\ldots, r$. Also, 
\begin{align*}
\begin{split}
&h\Big(\gamma_i^{m_1a_1+n_1b_1+m_2a_{2}+n_2b_{2}+\cdots+ m_ta_{t}+n_tb_{t}}\Big)=o\Big(\max\{\max({\bf m}), \max({\bf n})\}\Big).   
\end{split}    
\end{align*}
Since \begin{align*}
\begin{split}
&h\Big(\gamma_i^{m_1a_1+n_1b_1+m_2a_{2}+n_2b_{2}+\cdots+ m_ta_{t}+n_tb_{t}}\Big)\\&=|m_1a_1+n_1b_1+m_2a_{2}+n_2b_{2}+\cdots+ m_ta_{t}+n_tb_{t}|h(\gamma_i).
\end{split}    
\end{align*}
Thus, 
\begin{align*}
\begin{split}
|m_1a_1+n_1b_1+m_2a_{2}+n_2b_{2}+&\cdots+ m_ta_{t}+n_tb_{t}|\\&=o\Big(\max\{\max({\bf m}), \max({\bf n})\}\Big).    
\end{split}    
\end{align*}

Now, assume that $U$ and $V$ are separated. Then $\gamma_i$ can be only in one of the groups generated by the bases for the roots of $U$ and $V$. This implies that \eqref{eq3.14} cannot occur. This contradiction finishes the proof for (ii).
\end{proof}
\begin{proof}[Proof of Theorem \ref{thm1}.]
Let $S$ be a finite set of places of $K$, containing the archimedean ones and such that the bases $\alpha_{i1},\ldots, \alpha_{it}, \beta_{j1},\ldots, \beta_{jt}$  for the roots of $U$ and $V$ are $S$-units. Fix $v\in S$. By assumption, there exists $i\in \{1, \ldots, r\}$  or $h\in \{1, \ldots, s\}$ with 
\begin{equation*}
|\alpha_{i, j}|_v\geq 1 \text{ or } |\beta_{h, j}|_v\geq 1 \text{ for all } 1\leq j\leq t. 
\end{equation*} 
Let $\epsilon>0$. Using Lemma \ref{lemma3.1} for each $v\in S$ and $\epsilon_0<\epsilon/2|S|$, we have 
\[-\log^-|U({\bf m})|_v<\epsilon_0 \max({\bf m}), \text{ or } -\log^-|V({\bf n})|_v<\epsilon_0 \max({\bf n})\]
for all but finitely many $({\bf m}, {\bf n})\in \N^t\times\N^t$.
Thus, we get 
\[-\log^-\max\{|U({\bf m})|_v, |V({\bf n})|_v\}<\epsilon_0 \max\{\max({\bf m}),\max({\bf n})\}\]
for all but finitely many $({\bf m}, {\bf n})\in \N^t\times\N^t$.
Now taking summation over all $v\in S$,
\begin{align}\label{eq3.15}
\begin{split}
\sum_{v\in S}-\log^-\max\{|U({\bf m})|_v, |V({\bf n})|_v\}&<\sum_{v\in S}\epsilon_0 \max\{\max({\bf m}),\max({\bf n})\}\\&<\frac{\epsilon}{2} \max\{\max({\bf m}),\max({\bf n})\}.     
\end{split}
\end{align} for all but finitely many $({\bf m}, {\bf n})\in \N^t\times\N^t$.
We have, by definition,
\[\log \gcd(U({\bf m}), V({\bf n}))=\sum_{v\in M_K}-\log^-\max\{|U({\bf m})|_v, |V({\bf n})|_v\}.\]  
Suppose
\[\log \gcd(U({\bf m}), V({\bf n}))>\epsilon \max\{\max({\bf m}),\max({\bf n})\}\] satisfies for all but finitely many $({\bf m}, {\bf n})\in \N^t\times\N^t$, i.e.,
\begin{align}
\begin{split}
\sum_{v\in S}-\log^-\max\{|U({\bf m})|_v, |V({\bf n})|_v\}&-\sum_{v\notin S}\log^-\max\{|U({\bf m})|_v, |V({\bf n})|_v\}\\&>\epsilon \max\{\max({\bf m}),\max({\bf n})\}.   
\end{split}    
\end{align}
Thus,  
\[-\sum_{v\notin S}\log^-\max\{|U({\bf m})|_v, |V({\bf n})|_v\}>\frac{\epsilon}{2} \max\{\max({\bf m}),\max({\bf n})\}\]
for all but finitely many $({\bf m}, {\bf n})\in \N^t\times\N^t$. 
Then both the conclusions of Theorem \ref{thm1} follows from Theorem \ref{thm3.2}.
\end{proof}
\begin{proof}[Proof of Theorem \ref{thm2}]
Suppose that the group generated by the bases for the roots of $U$ and $V$ has a torsion subgroup of order $q$, then the following recurrences 
\begin{equation}\label{eq3.17}
(n_1,\ldots, n_t)\mapsto U(qn_1+r_1,\ldots, qn_t+r_t)  
\end{equation}
and
\begin{equation}\label{eq3.17a}
(n_1,\ldots, n_t)\mapsto V(qn_1+r_1,\ldots, qn_t+r_t)  
\end{equation}
have bases of roots that generate a torsion-free multiplicative group for $0\leq r_i\leq q-1, i=1,\ldots, t$. Thus, we may assume that $\Gamma$ is torsion-free. Let $\epsilon>0$. So, by Theorem \ref{thm1}(i), if the inequality
\begin{align*}
\log \gcd (U(qn_1+r_1,\ldots, qn_t+r_t),& V(qn_1+r_1,\ldots, qn_t+r_t))>\epsilon \max({\bf n})   
\end{align*}
satisfies for all but finitely many $(qn_1+r_1,\ldots, qn_t+r_t)$, then all but finitely many of them satisfy one of the following relations
\begin{equation*}
(m_1,\ldots, m_t)=(a_1k+b_1,\ldots, a_tk+b_t)  
\end{equation*}
and
\begin{equation*}
(n_1,\ldots, n_t)=(c_1k+d_1,\ldots, c_tk+d_t)    
\end{equation*}
with $k \in \Z$ and $a_j, b_j, c_j, d_j\in \Z, a_jc_j\neq 0$ for $j=1,\ldots, r_i$. Further, the multi-recurrences
$U(a_1k+b_1,\ldots, a_tk+b_t)$ and $V(c_1k+d_1,\ldots, c_tk+d_t)$ have a non-trivial common factor.

Next, if $U$ and $V$ are separated, then $\Gamma_U$ and $\Gamma_V$ have trivial intersection. Hence, the multi-recurrences in \eqref{eq3.17} and \eqref{eq3.17a} are also separated and are coprime. Then using Theorem \ref{thm1}(ii), we get conclusion(ii) of Theorem \ref{thm2}.
\end{proof}

\section*{Acknowledgement} 
The first author's research is supported by a UGC fellowship (Ref No. 221610077314).\\

{\bf AI Declaration:} AI was not used.

\bibliographystyle{amsplain}

\end{document}